\documentclass[11pt,letterpaper]{article}
\usepackage{amsmath,mathtools,amssymb,amsthm}
\usepackage{graphicx,booktabs,cite}
\usepackage{tikz}
\usepackage{authblk,etoolbox}
\usepackage[textwidth=6in,textheight=8.5in,top=1in,footskip=0.37in]{geometry}
\usepackage[hidelinks]{hyperref}
\allowdisplaybreaks[1]

\appto\normalsize{%
  \setlength{\abovedisplayskip}{8pt plus 2pt minus 3pt}%
  \setlength{\belowdisplayskip}{8pt plus 2pt minus 3pt}%
  \setlength{\abovedisplayshortskip}{2pt plus 2pt}%
  \setlength{\belowdisplayshortskip}{5pt plus 2pt minus 2pt}%
}

\appto\maketitle{\vspace{-2em}}

\numberwithin{equation}{section}
\newtheorem{theorem}{Theorem}[section]
\newtheorem{corollary}[theorem]{Corollary}
\newtheorem{lemma}[theorem]{Lemma}
\newtheorem{proposition}[theorem]{Proposition}

\newcommand{\one}{\mathbf 1}
\newcommand{\dd}{\,\mathrm{d}}
\hypersetup{pdftitle={On the minimum number of spanning trees in regular simple graphs},
pdfauthor={Shaohan Xu, Fengming Dong, Kexiang Xu},pdfsubject={Extremal graph theory},pdfkeywords={Spanning trees, regular graphs, maximum degree, cycle rank},
bookmarksnumbered=true,bookmarksopen=true,bookmarksopenlevel=1}

\begin{document}

\title{On the minimum number of spanning trees\\in regular simple graphs}

\author[1,2\thanks{Corresponding author. Email: xush0928@163.com}]
{Shaohan Xu}

\author[3\thanks{Email: fengming.dong@nie.edu.sg and donggraph@163.com}]
{Fengming Dong}

\author[1,2\thanks{Email: kexxu1221@126.com}]
{Kexiang Xu}

\affil[1]{\footnotesize School of Mathematics,
	Nanjing University of Aeronautics and Astronautics,
	Nanjing, Jiangsu, 210016, PR China}

\affil[2]
{\footnotesize
MIIT Key Laboratory of Mathematical Modelling and High Performance Computing of Air  Vehicles, Nanjing, Jiangsu, 210016, PR China
}

\affil[3]{\footnotesize National Institute of Education, Nanyang Technological University, Singapore}

\date{}

\maketitle

\begin{abstract}
\setlength{\emergencystretch}{1.5em}
Let $\tau(G)$ denote the number of spanning trees of a graph $G$.
For each integer $d\ge3$, let $\mathcal C(n,d)$ be the class of
connected $d$-regular simple graphs of order $n$ and set
\mbox{$c(d)=\liminf_{n\to\infty}\bigl\{\tau(G)^{1/n}:G\in\mathcal C(n,d)\bigr\}$}.
Answering a question of
Alon~\href{https://doi.org/10.1002/rsa.3240010204}{[{\em Random Struct.\ Algorithms} {\bf 1} (1990), 175--181]},
we show that for every integer $d\ge3$,
\[
 c(d)=\big[(d+1)^{d-2}(d-1)\big]^{1/(d+1)}.
\]
In fact, the minimum of $\tau(G)^{1/n}$ over $G\in\mathcal C(n,d)$
converges to $c(d)$ as $n\to\infty$. For every $G\in\mathcal C(n,d)$
we also obtain
\[
 \tau(G)\ge \frac{dn}{(d-2)n+2}\,c(d)^n,
\]
with equality if and only if $G\cong K_{d+1}$.
Moreover, we confirm Robson's conjecture that every connected simple
graph of maximum degree at most $d$ and cycle rank $\mu$ has at
least \mbox{$(d+1)^{2\mu/d}$} spanning trees. Equality holds precisely
for trees and for $K_{d+1}$.
\end{abstract}

\medskip

\section{Introduction}
Throughout the paper, all graphs are finite, undirected and simple
unless stated otherwise. Let $G$ be a graph with vertex set $V(G)$
and edge set $E(G)$. A spanning tree of $G$ is a tree with vertex
set $V(G)$ and edge set contained in $E(G)$. Denote by $\tau(G)$  the number
of spanning trees of $G$. For $v\in V(G)$, let $N_G(v)$
and $N_G[v]$ denote the open and closed neighbourhoods of $v$,
respectively. The degree of $v$ is $d_G(v)=|N_G(v)|$. We write
$\delta(G)$ and $\Delta(G)$ for the minimum and maximum degrees
of $G$, respectively. A graph is $d$-regular if every vertex has
degree $d$. For each integer $d\ge3$, let $\mathcal C(n,d)$ be the
class of connected $d$-regular simple graphs of order $n$.

The maximum and minimum numbers of spanning trees in connected
regular graphs have been extensively studied. For fixed $d\ge3$,
both grow exponentially with $n$, so it is natural to consider
$\tau(G)^{1/n}$. Throughout, $n$ tends to infinity through the
admissible orders $n\ge d+1$ for which $dn$ is even. The upper
and lower limits below are taken over the sequences of maxima
and minima at these orders, respectively.

In 1983, McKay~\cite{McKay} determined the exponential growth
rate of the maximum number of spanning trees in connected
$d$-regular graphs by proving that
\[
 \limsup_{n\to\infty}
 \bigl\{\tau(G)^{1/n}:G\in\mathcal C(n,d)\bigr\}
 =\frac{(d-1)^{d-1}}{(d^2-2d)^{d/2-1}}.
\]
Chung and Yau~\cite[Theorem~4]{CY} subsequently gave an explicit
asymptotic upper bound on $\tau(G)$ with this exponential rate.
Regularity also arises when only the
order and size of the graph are prescribed. Recently,
Constantine~\cite{Constantine} proved that every graph $G$ maximising
$\tau(G)$ among all simple graphs with $n\ge3$ vertices and $m\ge n$
edges is \emph{almost regular}, that is, $\Delta(G)-\delta(G)\le1$.
In particular, every such graph is $d$-regular when $2m=dn$.

Now we turn to the minimum number of spanning trees in connected
regular graphs. For each integer $d\ge3$, let
\[
 c(d)=\liminf_{n\to\infty}
 \bigl\{\tau(G)^{1/n}:G\in\mathcal C(n,d)\bigr\}.
\]
In 1990, Alon~\cite[Theorem~1.1 and Proposition~2.2]{Alon} proved that
\begin{equation}\label{sharp}
 d-O\left(\frac{d(\ln\ln d)^2}{\ln d}\right)
 \le c(d)\le
 \big[(d+1)^{d-2}(d-1)\big]^{1/(d+1)}
 =d-\Theta(\ln d),
\end{equation}
where the asymptotic estimates refer to $d\to\infty$. The explicit
upper bound holds for every integer $d\ge3$. Alon also proved
that $c(d)\ge\sqrt{2}$ and asked for the exact value of $c(d)$
for each $d\ge3$~\cite[Section~3, item~3]{Alon}.
In 1995, Kostochka~\cite{Kostochka} refined the first part of
Alon's argument and obtained  a lower bound on $\tau(G)$ in terms of
the degree sequence of $G$. For $d$-regular graphs, his result
improves the asymptotic lower bound in \eqref{sharp} to
$c(d)\ge d-O((\ln d)^2)$.

Kostochka~\cite{Kostochka} also answered Alon's question for $d=3$.
In 2024, Sereni and Yilma~\cite{SY} settled the case $d=4$.
Their results follow from lower bounds for connected graphs with
degrees in $\{2,3\}$ and $\{2,3,4\}$, respectively. To state these
bounds, let $n_i=n_i(G)$ count the vertices of degree $i$ in $G$.
Write $K_n$ for the complete graph of order $n$ and $K_6^-$ for
the graph obtained from $K_6$ by deleting a perfect matching.

\begin{theorem}[Kostochka~{\cite[Theorem~2]{Kostochka}}]
\label{kostochka}
Let $G$ be a connected graph whose vertex degrees belong to
$\{2,3\}$. Then either $G\cong K_4$ or
\[
 \tau(G)\ge 2^{3(n_3+2)/4}.
\]
\end{theorem}

\begin{theorem}[Sereni and Yilma~{\cite[Theorem~2]{SY}}]
\label{sereni-yilma}
Let $G$ be a connected graph whose vertex degrees belong to
$\{2,3,4\}$. Then
\[
 \tau(G)\ge 75^{n_4/5+n_3/10+1/5},
\]
unless $G\cong K_5$ or $G\cong K_6^-$.
\end{theorem}

For $d=3,4$ and $n>6$, none of the exceptional graphs belongs to
$\mathcal C(n,d)$. In the corresponding bound, set $n_d=n$ and
$n_i=0$ for $i\ne d$, take $n$th roots and let $n\to\infty$.
Together with the upper bound in \eqref{sharp}, this gives
$c(3)=2^{3/4}$ and $c(4)=75^{1/5}$.
More recently, Barritz~\cite[Theorem~1 and Section~2]{Barritz}
determined the least possible limit of $\tau(G)^{1/n}$ for each
fixed $d\ge10^6$ when the ratio of the number of triangles to
$n$ tends to a prescribed value. It follows from his result that,
for every integer $d\ge10^6$,
\[
 c(d)=\big[(d+1)^{d-2}(d-1)\big]^{1/(d+1)}.
\]

For connected loopless regular multigraphs, the corresponding
problem has been completely solved.
Bogdanowicz~\cite{Bogdanowicz} settled the cubic case for
every even $n\ge6$. Subsequently, Pek\'arek, Sereni and
Yilma~\cite{PSY} determined the minimum number of spanning
trees and characterised all extremal multigraphs for all
possible values of $n$ and $d$.

In this paper, we return to simple graphs and answer Alon's
question for every integer $d\ge3$. We also show that the minimum
of $\tau(G)^{1/n}$ converges to $c(d)$ and obtain a lower bound
on $\tau(G)$ at each admissible order.

\begin{theorem}\label{regular}
For every integer $d\ge3$,
\[
 c(d)=\big[(d+1)^{d-2}(d-1)\big]^{1/(d+1)}.
\]
The minimum of $\tau(G)^{1/n}$ over $G\in\mathcal C(n,d)$ converges
to $c(d)$ as $n\to\infty$. Moreover, every $G\in\mathcal C(n,d)$
satisfies
\begin{equation}\label{regular-bound}
 \tau(G)\ge \frac{dn}{(d-2)n+2}\,c(d)^n
          \ge \frac{d+1}{d-1}\,c(d)^n.
\end{equation}
Equality holds in either inequality if and only if $G\cong K_{d+1}$.
\end{theorem}

For a connected graph $H$, the \emph{cycle rank} of $H$
is defined by $\mu(H)=|E(H)|-|V(H)|+1$.
If the vertex degrees of $H$ belong to $\{2,3,4\}$, then
the degree-sum formula gives
\[
 2\mu(H)=2+n_3(H)+2n_4(H).
\]
Thus, under their respective degree hypotheses and apart
from the stated exceptions, the bounds in
Theorems~\ref{kostochka} and~\ref{sereni-yilma} take
the common form
\[
 \tau(H)\ge c(d)^{2\mu(H)/(d-2)}
\]
for $d=3$ and $d=4$, respectively.

All the exceptions are regular of the corresponding degree.
For fixed $d\ge3$, call a graph $H$ \emph{deficient} if
$\Delta(H)\le d$ and $\delta(H)<d$. In particular, deleting a
non-bridge $e$ from $G\in\mathcal C(n,d)$ leaves a connected
deficient graph with $2\mu(G-e)=(d-2)n$. For $d=3,4$, the
preceding bound therefore gives $\tau(G-e)\ge c(d)^n$.

The next theorem extends the cycle rank bound to all connected
deficient graphs for $d\ge5$ and characterises equality. We write
$K_{d+1}-e$ for the graph obtained from $K_{d+1}$ by deleting one
edge and regard each bridge as a block of order two.

\begin{theorem}\label{main}
Let $d\ge5$ be an integer and let $H$ be a connected
deficient graph. Then
\[
 \tau(H)\ge
 \big[(d+1)^{d-2}(d-1)\big]^{2\mu(H)/((d+1)(d-2))},
\]
with equality if and only if $H$ consists of a single vertex
or every block of $H$ is isomorphic to either $K_2$
or $K_{d+1}-e$.
\end{theorem}

Robson~\cite[Conjecture~1]{Robson} conjectured that $K_{d+1}$
minimises $\tau(H)^{1/\mu(H)}$ among connected graphs $H$ with
$\Delta(H)\le d$ and $\mu(H)>0$. He proved the conjecture for $d=3$.
Since $\mu(K_{d+1})=d(d-1)/2$ and $\tau(K_{d+1})=(d+1)^{d-1}$,
the proposed minimum is $(d+1)^{2/d}$. We confirm the
conjecture for every $d\ge3$ and determine all cases of equality.

\begin{corollary}\label{robson}
For an integer $d\ge3$, let $H$ be a connected graph
with $\Delta(H)\le d$. Then
\[
 \tau(H)\ge (d+1)^{2\mu(H)/d},
\]
with equality if and only if $H$ is a tree or $H\cong K_{d+1}$.
\end{corollary}

Robson~\cite[Conjecture~2]{Robson} also proposed a lower bound
on the factor by which the number of spanning trees increases
when a vertex of prescribed degree is added to a graph of
bounded maximum degree. He verified this conjecture for
$d\le11$. We establish it for all $d$ as a consequence of
Lemma~\ref{cut-count}.

\section{From deficient graphs to regular graphs}\label{prelim}

We deduce Theorem~\ref{regular} and Corollary~\ref{robson}
from Theorems~\ref{kostochka} and~\ref{sereni-yilma} for $d=3,4$
and from Theorem~\ref{main} for $d\ge5$. We prove the latter in
Sections~\ref{strongsection}--\ref{integrals}. Fix $d\ge3$ and
write $U_d$ for the upper bound in \eqref{sharp}.
By Alon's count~\cite[p.~178]{Alon} and the definition of cycle rank,
\begin{equation}\label{block}
 \tau(K_{d+1}-e)=(d-1)(d+1)^{d-2}=U_d^{d+1},
 \qquad 2\mu(K_{d+1}-e)=(d+1)(d-2).
\end{equation}
It is convenient to set
\begin{equation}\label{logbase}
 g=\frac{\ln\tau(K_{d+1}-e)}{2\mu(K_{d+1}-e)}
   =\frac1{d+1}\left(\ln(d+1)+\frac{\ln(d-1)}{d-2}\right)
   =\frac{\ln U_d}{d-2}.
\end{equation}
For $d\ge5$, Theorem~\ref{main} asserts that every connected
deficient graph $H$ satisfies
\begin{equation}\label{basic}
                    \ln\tau(H)\ge2g\mu(H).
\end{equation}

For $d=3,4$, \eqref{basic} follows from Theorems~\ref{kostochka}
and~\ref{sereni-yilma}. It holds with equality for trees. Otherwise,
delete leaves successively until the minimum degree is at least
two. This preserves $\tau$ and $\mu$. The remaining graph cannot
be $d$-regular, since then no edge of $H$ could leave it and $H$
itself would be $d$-regular. This excludes all exceptional graphs.
The identity $2\mu=2+\sum_{i=2}^d(i-2)n_i$ now gives \eqref{basic}.

The following identity will be used both for the upper bound and
for cuts of size two. Let $X_1,\ldots,X_t$ be pairwise
disjoint connected graphs, where $t\ge2$. In each $X_i$ mark two
vertices $x_i,y_i$, distinct unless $X_i$ is a singleton. Form $W$
by adding the $t$ edges $y_i x_{i+1}$, called \emph{links}, where
$x_{t+1}=x_1$. If $t=2$, assume that at least one piece has more
than one vertex so that $W$ is simple. Let $R_i$ be the effective
resistance between $x_i$ and $y_i$ in $X_i$ with unit edge
resistances, taking $R_i=0$ for a singleton. Then
\begin{equation}\label{eq:cycle-pieces}
 \tau(W)=\left(t+\sum_{i=1}^t R_i\right)\prod_{i=1}^t\tau(X_i).
\end{equation}
Indeed, a spanning tree must contain at least $t-1$ links to
connect the $t$ pieces. If it omits one link, its restriction to
every piece is a spanning tree. If it contains all $t$ links,
deleting them leaves $t+1$ components. Thus exactly one piece
$X_i$ contains two components, which must separate $x_i$ from
$y_i$ to avoid a cycle. Conversely, every such choice gives a
spanning tree of $W$. There are $R_i\tau(X_i)$ spanning forests
of $X_i$ consisting of two trees that separate the marked
vertices~\cite{BEFKS}. Summing over the omitted link or the split
piece gives \eqref{eq:cycle-pieces}. If the marked vertices are
distinct and have degrees at most $r$ in $X_i$, the resistance
bounds in~\cite[(5) and (6)]{EG} give
\begin{equation}\label{resistance}
 R_i\ge 2/(r+1),\qquad R_i\ge 2/r\quad\text{if }x_iy_i\notin E(X_i).
\end{equation}
For $X_i\cong K_2$, this follows directly from $R_i=1$.

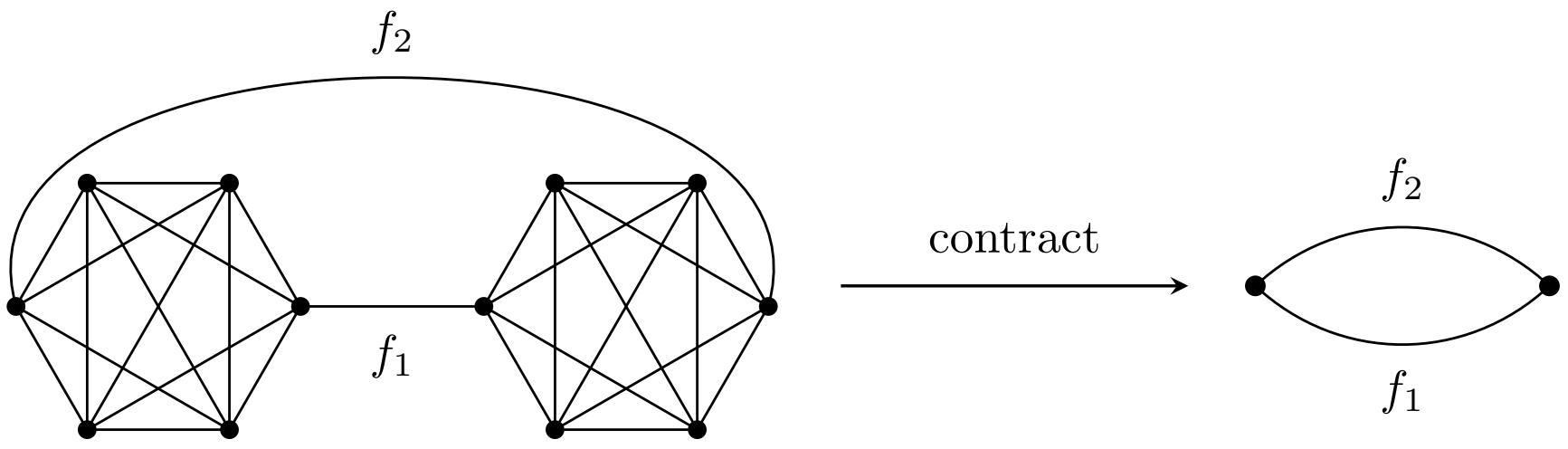
\begin{figure}[htbp]
\centering
\begin{tikzpicture}[line width=.53pt,font=\small]
  \foreach \shift in {0,3.42}{
   \begin{scope}[xshift=\shift cm]
    \foreach \i in {1,...,6}{\coordinate (p\i) at ({(\i-1)*60}:1.04);}
    \foreach \i/\j in {1/2,1/3,1/5,1/6,2/3,2/4,2/5,2/6,3/4,3/5,3/6,4/5,4/6,5/6}
       \draw (p\i)--(p\j);
    \foreach \i in {1,...,6}{\fill (p\i) circle(1.95pt);}
   \end{scope}
  }
  \draw (1.04,0)--node[below=2pt] {$f_1$} (2.38,0);
  \draw (-1.04,0) .. controls (-1.65,2.23) and (5.07,2.23) ..
      node[midway,above=1pt] {$f_2$} (4.46,0);
  \draw[->,>=stealth,line width=.64pt] (4.99,.15)--(7.53,.15)
      node[midway,above=3pt] {contract};
  \draw (8.02,.15) to[bend left=43] node[midway,above=1.5pt] {$f_2$} (10.17,.15);
  \draw (8.02,.15) to[bend right=43] node[midway,below=1.5pt] {$f_1$} (10.17,.15);
  \fill (8.02,.15) circle(2.15pt) (10.17,.15) circle(2.15pt);
\end{tikzpicture}
\caption{Contracting each copy of $K_6-e$ in $G$ to a vertex and
discarding loops leaves the parallel edges $f_1$ and $f_2$.}
\label{fig:pieces}
\end{figure}

For example, let $G$ be the $5$-regular graph in Figure~\ref{fig:pieces}.
In each copy of $K_6-e$, the four common neighbours of the marked
vertices are equipotential. Hence $R_1=R_2=1/2$ and
$\tau(G)=3\cdot864^2$ by \eqref{block} and \eqref{eq:cycle-pieces}.
Deleting $f_2$ leaves $f_1$ as a bridge, so $\tau(G-f_2)=864^2$,
attaining equality in \eqref{basic}.

\begin{proof}[\textbf{Proof of Theorem~\ref{regular}}]
We first prove \eqref{regular-bound} with $U_d$ in place of $c(d)$.
Let $G\in\mathcal C(n,d)$ and put $m=dn/2$.

Suppose first that $G$ is bridgeless. For every edge $e$, the graph
$G-e$ is connected and deficient, with $2\mu(G-e)=(d-2)n$.
By \eqref{basic}, $\tau(G-e)\ge U_d^n$. Each spanning tree of $G$
avoids exactly $m-n+1$ edges, so counting pairs consisting of a
spanning tree and an edge it avoids gives
\begin{equation}\label{delavg}
 (m-n+1)\tau(G)=\sum_{e\in E(G)}\tau(G-e)\ge m U_d^n .
\end{equation}
Dividing by $m-n+1=((d-2)n+2)/2$ gives the first inequality.

Suppose equality holds in \eqref{delavg}. Then
$\tau(G-e)=U_d^n$ for every edge $e$. We show that this forces
$n=d+1$. For $d\ge5$,
\[
 \tau(G-e)=\frac{m-n+1}{m}\tau(G)>\tfrac12\tau(G).
\]
For any two distinct edges $e,f$, the sets of spanning trees
avoiding $e$ and avoiding $f$ therefore intersect. In particular,
$G-e-f$ is connected, so $G-e$ is bridgeless. The equality
statement in Theorem~\ref{main} now implies that every block of
$G-e$ is isomorphic to $K_{d+1}-e$.
Two such blocks cannot meet at a vertex, since its degree would
be at least $2(d-1)>d$. Thus $G-e$ has a single block and $n=d+1$.

For $d=4$, raising $\tau(G-e)=75^{n/5}$ to the fifth power and
comparing the exponents of the prime $3$ gives $5\mid n$.
If $n>5$, then $n\ge10$, so Theorem~\ref{sereni-yilma} applies
to $G$ itself. As $U_4=75^{1/5}>2$, we obtain
\[
 \tau(G)\ge U_4^{n+1}>2U_4^n>\frac{2n}{n+1}U_4^n,
\]
contrary to equality.

For $d=3$, the integrality of $\tau(G-e)=2^{3n/4}$ gives $n=4j$
for some integer $j\ge1$. Substituting into \eqref{delavg} yields
$\tau(G)=6j\,2^{3j}/(2j+1)$. Since $2j+1$ is coprime to both
$2$ and $j$, it divides $3$. Thus $j=1$ and $n=4$.

Suppose next that $G$ has a bridge. Deleting it leaves two
connected deficient graphs whose spanning tree counts multiply
to $\tau(G)$ and whose cycle ranks sum to $\mu(G)$. Applying
\eqref{basic} to both gives $\tau(G)\ge U_d^{n+2/(d-2)}$.
For $d\ge5$ we have
$U_d^{d+1}\ge4\cdot6^{d-2}>3^{d+1}$, and consequently
\[
 U_d^{2/(d-2)}>e^{2/(d-2)}>1+\frac2{d-2}>\frac{dn}{(d-2)n+2}.
\]
If $d$ is even, every cut has even size, so only the cubic case
remains. Here the factor $U_3^2=2^{3/2}$ falls short of $3n/(n+2)$
for large $n$. We improve it to $3$ by modifying one side of a bridge.

Choose a bridge $b$ so that one component $C$ of $G-b$ has
minimum order among all components obtained by deleting a bridge.
Write $B$ for the other component. The graph $C$ is bridgeless,
since a bridge of $C$ would cut off a smaller component not
containing the end of $b$ in $C$. Let $v$ be the unique vertex
of degree two in $C$ and let $x,y$ be its neighbours.

If $xy\notin E(C)$, put $C'=C-v$. The two edges at $v$ lie on
a common cycle, so $C'$ is connected. Both $x$ and $y$ have
degree two in $C'$, and their effective resistance $R$ is at
least one by \eqref{resistance}. Applying \eqref{eq:cycle-pieces}
to $C'$ and the singleton $\{v\}$ gives
$\tau(C)=(2+R)\tau(C')\ge3\tau(C')$.

If $xy\in E(C)$, form $C'$ by contracting the triangle $vxy$
and discarding the loops. The two edges leaving the triangle
have distinct ends outside it, since otherwise the third edge
at their common end would be a bridge of $C$. Thus $C'$ is
simple. Each spanning tree of $C'$ lifts to three spanning trees
of $C$, one for each choice of two edges of the triangle.
Again $\tau(C)\ge3\tau(C')$.

In both cases $C'$ is connected and deficient, and
$\mu(C')=\mu(C)-1$. Hence $\mu(C')+\mu(B)=\mu(G)-1=n/2$.
Applying \eqref{basic} to $C'$ and $B$ gives
\[
 \tau(G)=\tau(C)\tau(B)\ge3\tau(C')\tau(B)
        \ge3U_3^n>\frac{3n}{n+2}U_3^n.
\]

The second inequality in \eqref{regular-bound} is equivalent to
$n\ge d+1$. In either inequality, equality requires $n=d+1$ and
hence $G\cong K_{d+1}$. Conversely, both equalities hold since
$\tau(K_{d+1})=(d+1)^{d-1}=\frac{d+1}{d-1}U_d^{d+1}$.

To prove convergence we need a matching exponential upper bound
at every sufficiently large admissible order. Write $n=t(d+1)+r$
with $d+1\le r\le2d+1$. For large $n$ we have $t\ge1$.
Since $dr$ is even, form a $d$-regular graph on $r$ vertices
arranged in a circle by joining each vertex to its
$\lfloor d/2\rfloor$ nearest neighbours in each direction and adding the antipodal
matching if $d$ is odd. Delete one edge of the Hamilton cycle
around the circle. Join the remaining connected graph cyclically
to $t$ copies of $K_{d+1}-e$, marking the ends of each deleted edge.
The resulting graph $W$ belongs to $\mathcal C(n,d)$.
For fixed $d$, the extra piece has bounded order, tree count
and effective resistance. By \eqref{block} and \eqref{eq:cycle-pieces},
for some constant $C_d$ we have
\[
 U_d^n\le\min_{G\in\mathcal C(n,d)}\tau(G)
 \le\tau(W)\le C_d(t+1)U_d^{\,t(d+1)}\le C_d n U_d^n .
\]
Taking $n$th roots and letting $n\to\infty$ shows that the
minimum of $\tau(G)^{1/n}$ converges to $U_d$. In particular,
$c(d)=U_d$, as required.
\end{proof}

\begin{proof}[\textbf{Proof of Corollary~\ref{robson}}]
Since $\ln(1+x)/x$ decreases for $x>0$,
$\ln(d-1)/(d-2)>\ln(d+1)/d$. Thus $g>\ln(d+1)/d$ by
\eqref{logbase}. If $H$ is deficient, \eqref{basic} gives the
bound, strictly when $\mu(H)>0$.

If $H$ is $d$-regular, write $n=d+1+r$. By \eqref{regular-bound}
and \eqref{block}, using $c(d)=U_d$ and $\ln U_d=(d-2)g$,
\[
 \tau(H)\ge (d+1)^{d-1}U_d^r
          \ge(d+1)^{d-1+(d-2)r/d}=(d+1)^{2\mu(H)/d}.
\]
The second inequality is strict for $r>0$. Equality holds for trees and $K_{d+1}$.
\end{proof}

\section{A stronger bound for bridgeless graphs}\label{strongsection}

Fix $d\ge5$ for the rest of the paper. Since $\ln\tau$ and $\mu$
are additive over blocks, it suffices to prove \eqref{basic} for
bridgeless deficient graphs. We strengthen the bound to keep track
of the degrees lost when a graph is split along an edge cut.

For a graph $X$ with $\Delta(X)\le d$, define its \emph{total
deficiency} by
\[
 A(X)=\sum_{v\in V(X)}(d-d_X(v))=d|V(X)|-2|E(X)|.
\]
Thus $X$ is deficient precisely when $A(X)>0$. If $X$ is connected,
\begin{equation}\label{rank}
 2\mu(X)=(d-2)|V(X)|+2-A(X).
\end{equation}

A cut of size $\ell$ with induced sides $X_1,X_2$ gives
$A(X_1)+A(X_2)=A(X)+2\ell$. Thus adding a multiple of $A(X)-2$
to the right side of \eqref{basic} leaves equality intact for
$K_{d+1}-e$ and yields a gain proportional to $2(\ell-1)$ when
we sum over the two sides. For a cycle, however, $A(X)=(d-2)n$
while $\tau(X)=n$. We therefore count the deficiency of at most
two vertices of degree two. Writing $x_+=\max\{x,0\}$, we set,
for connected $X$,
\begin{equation}\label{excess}
 F(X)=\ln\tau(X)-2g\mu(X)
      -\varepsilon\bigl[A(X)-2-(d-2)(n_2(X)-2)_+\bigr].
\end{equation}
The constant $\varepsilon$ and the cut sizes $k$ and $s$ used in
Section~\ref{structure} are given in Table~\ref{params}.
We also put $h=\min\{2k-2,s\}$. All terminating decimals in the
inequalities below denote exact rational numbers.

\begin{table}[htbp]
\centering
\caption{Parameters for the bound on $F$ and the sizes of edge cuts.}\label{params}
\small
\begin{tabular}{@{}cccc@{}}
\toprule
$d$&$\varepsilon$&$k$&$s$\\
\midrule
$5,6$&$0.42/(d+1)$&$4$&$7$\\
$7$&$0.42/(d+1)$&$5$&$8$\\
$8$--$15$&$0.42/(d+1)$&$\lceil (d+1)/2\rceil$&$\lfloor (d+1)/2\rfloor+4$\\
$16$--$18$&$0.28/(d-2)$&$\lceil (d+1)/2\rceil$&$\lceil (d+1)/2\rceil+3$\\
$19$--$26$&$0.28/(d-2)$&$\lceil0.47(d+1)\rceil$&$\lceil (d+1)/2\rceil+3$\\
$\ge27$&$0.28/(d-2)$&$\lceil0.47(d+1)\rceil$&$\lceil (d+1)/2\rceil+2$\\
\bottomrule
\end{tabular}
\end{table}

\begin{proposition}\label{strong}
Let $X$ be a connected bridgeless deficient graph on at least two
vertices. If $X$ is not isomorphic to $K_{d+1}-e$, then
\begin{equation}\label{eq:strong-defect}
                   F(X)>\varepsilon(2-A(X))_+.
\end{equation}
For $X\cong K_{d+1}-e$ we have $F(X)=0$.
\end{proposition}

\begin{proof}[\textbf{Proof of Theorem~\ref{main}}]
The assertion is immediate if $H$ consists of a single vertex.
Every block is deficient. This holds by hypothesis if $H$ itself
is a block, and each proper block has a vertex incident with an
edge outside the block. Let $X$ be a block of order at least three.
Then $X$ is bridgeless. If $X$ is not isomorphic to
$K_{d+1}-e$, Proposition~\ref{strong} and \eqref{excess} give
\[
 \ln\tau(X)-2g\mu(X)>
 \varepsilon\bigl[(A(X)-2)_+-(d-2)(n_2(X)-2)_+\bigr]\ge0 .
\]
Here the first inequality uses $A-2+(2-A)_+=(A-2)_+$ with
$A=A(X)$, and the second follows from $A(X)\ge(d-2)n_2(X)$.
For $K_{d+1}-e$ and $K_2$ the difference on the left is zero.
Every spanning tree of $H$ restricts to a spanning tree in each
block, and these trees can be chosen independently. Thus $\ln\tau(H)$
is the sum of the corresponding logarithms over all blocks. Since
$\mu$ is also additive over blocks, summation proves the bound
and the stated characterisation of equality.
\end{proof}

It remains to prove Proposition~\ref{strong}. We first bound the
sizes of edge cuts in a minimum counterexample (Lemma~\ref{lem:boosted}).
These bounds allow us to exclude orders up to $2d+2$ by estimating
the first positive Laplacian eigenvalue (Section~\ref{moments}).
For larger orders we compare the graph with a weighted path
(Section~\ref{finitepath}) and estimate the resulting integral
(Section~\ref{integrals}).

\section{Edge cuts in a minimum counterexample}\label{structure}

Suppose that Proposition~\ref{strong} fails for the fixed degree
bound $d$. Throughout Sections~\ref{structure}--\ref{integrals},
let $H$ be a counterexample of minimum order and write
$n=|V(H)|$, $A=A(H)$ and $\mu=\mu(H)$. As
$F(K_{d+1}-e)=0$ by \eqref{block}, $H$ is not isomorphic to
$K_{d+1}-e$. Since $A$ is a positive integer,
\begin{equation}\label{eq:counterexample}
 F(H)\le\varepsilon(2-A)_+\le\varepsilon.
\end{equation}

To compare $F(H)$ with the sum of $F$ over smaller graphs, put
$a=(d-2)\varepsilon$ and $\gamma=2(g-\varepsilon)$. By \eqref{rank},
\[
 F(X)=\ln\tau(X)-\gamma\mu(X)-a\bigl(|V(X)|-(n_2(X)-2)_+\bigr).
\]
We shall use the bounds
\begin{equation}\label{constants}
 a\ge0.21,\quad \gamma+a<\ln(2+2/d),\quad
 \gamma+2a<\min\{\ln(8/3+2/d),\tfrac32\ln2\}.
\end{equation}
For $5\le d\le15$ these follow by direct substitution. For $d\ge16$
we have $a=0.28$ and $g<0.179$, since both terms in \eqref{logbase}
decrease with $d$. Thus $\gamma+a<0.638$ and $\gamma+2a<0.918$, as required.

All finite comparisons involving logarithms below can be checked
by rational arithmetic. After extracting powers of two, it suffices
to bound $\ln x$ for $1\le x\le2$. With $z=(x-1)/(x+1)$, bounding
the tail of the power series for $\ln((1+z)/(1-z))$ by a geometric
series gives
\begin{equation}\label{logseries}
 0\le\ln x-2\sum_{i=0}^{12}\frac{z^{2i+1}}{2i+1}
 \le \frac{2z^{27}}{27(1-z^2)}<1.2\cdot10^{-14}.
\end{equation}

\subsection{Cut vertices and cuts of size two}

\begin{lemma}\label{lem:cut-vertex}
The graph $H$ is $2$-connected.
\end{lemma}
\begin{proof}
Suppose $H$ splits at a cut vertex $v$ into two connected graphs
$X,Y$ sharing only $v$, each with at least two vertices. Both are
deficient at $v$ and bridgeless, since every cycle lies in one part.
By minimality, $F(X),F(Y)\ge0$. At least one inequality is strict,
since $A(X)+A(Y)=A+d>4$ rules out two copies of $K_{d+1}-e$.

Since $X$ and $Y$ are bridgeless, $v$ has degree at least two
in each and hence at least four in $H$. Only $v$ can acquire
degree two in either part. Thus, if $X$ contains $i$ vertices
of degree two in $H$, then $(n_2(X)-2)_+\le(i-1)_+$. Applying
the same argument to $Y$ gives
\[
 (n_2(X)-2)_++(n_2(Y)-2)_+\le(n_2(H)-1)_+
 \le(n_2(H)-2)_++1 .
\]
The extra unit is offset by $|V(X)|+|V(Y)|=n+1$. By additivity
of $\ln\tau$ and $\mu$, we obtain $F(H)\ge F(X)+F(Y)>0$,
a contradiction if $A\ge2$. If $A=1$, then $n_2(H)=0$ and
the correction terms for vertices of degree two vanish. Hence
$F(H)=F(X)+F(Y)+a>\varepsilon$, again contradicting
\eqref{eq:counterexample}.
\end{proof}

We shall repeatedly partition $V(H)$ into $t\ge2$ parts inducing
connected bridgeless graphs $X_i$. Put
\[
 q=|\{i:|V(X_i)|=1\}|+\sum_i(n_2(X_i)-2)_+ .
\]
Here $q$ counts the singleton parts and, in each other part,
the vertices of degree two in excess of the first two.
Every part is deficient, since it has a vertex incident with
an edge to another part. By minimality, $F(X_i)\ge0$ for every
nonsingleton part, whereas $F(K_1)=-a$. If $\ell$ edges join
distinct parts, then $\mu-\sum_i\mu(X_i)=\ell-t+1$. Subtracting
$\sum_iF(X_i)$ from $F(H)$ and using these bounds gives
\begin{equation}\label{split}
 F(H)\ge\ln\frac{\tau(H)}{\prod_i\tau(X_i)}
  -\gamma(\ell-t+1)-a\bigl(q-(n_2(H)-2)_+\bigr).
\end{equation}

For $\varnothing\ne S\subsetneq V(H)$, write $\partial S$ for the
edges with exactly one end in $S$. The two induced graphs on $S$ and
its complement are the \emph{sides} of the cut. A cut is
\emph{nontrivial} if both sides have at least two vertices.

\begin{lemma}\label{lem:two-cut}
The graph $H$ has no cut of size two.
\end{lemma}
\begin{proof}
Suppose $H$ has a cut of size two. Choose a nontrivial such cut
if possible.
Each side is connected, since each of its components must be
incident with at least two cut edges. Every bridge in a side
separates the ends of the two cut edges there, as otherwise
it would be a bridge of $H$. Hence the components obtained by
deleting the bridges in that side form a chain, with the two
cut edges at opposite ends. Together the two chains form a cycle
of $t\ge2$ bridgeless graphs $X_1,\ldots,X_t$ joined by $t$
edges, which we call links.

For each nonsingleton $X_i$ the links have distinct ends by
Lemma~\ref{lem:cut-vertex}. With $R_i$ as in \eqref{eq:cycle-pieces},
the bound \eqref{split} becomes
\[
 F(H)\ge\ln\Bigl(t+\sum_i R_i\Bigr)-\gamma-a\bigl(q-(n_2(H)-2)_+\bigr).
\]

Each singleton has degree two in $H$. In a nonsingleton piece
only the two link ends can acquire degree two, so its contribution
to $q$ is at most the number of vertices of degree two in $H$
that it contains. Thus $q\le n_2(H)$. Also, the link ends in
each nonsingleton piece have degree at most $d-1$ there, so
$R_i\ge2/d$ by \eqref{resistance}. If $A=1$, then
$q=n_2(H)=0$, so there are no singletons and
$F(H)\ge\ln(2+2/d)-\gamma>a>\varepsilon$, a contradiction.

We may therefore assume $A\ge2$, so $F(H)\le0$. Since
$q-(n_2(H)-2)_+\le2$ and $\gamma+2a<\ln3$, we must have $t=2$.
At least one piece is a nonsingleton by simplicity. As
$\gamma+a<\ln(2+2/d)$, the integer $q-(n_2(H)-2)_+$ must equal two.
This forces $q=n_2(H)\ge2$. Some nonsingleton $X_i$ contributes
to $q$, and equality in the count above forces both its link
ends $x_i,y_i$ to have degree two in $X_i$.

By \eqref{resistance}, $R_i\ge2/3$. If the other piece were
a nonsingleton, then $t+\sum_iR_i\ge8/3+2/d$, contradicting
\eqref{constants}. If $x_i,y_i$ were nonadjacent, we would have
$R_i\ge1$ and hence $t+\sum_iR_i\ge3$, again impossible.
Thus $x_i,y_i$ and the singleton form a triangle with exactly
two edges leaving it. Since $t=2$, the original cut isolates
the singleton. By our choice of cut, the cut around the triangle
must also be trivial. Hence only one vertex lies outside it,
so $H\cong K_4-e$. But $F(H)=\ln8-2(\gamma+2a)>0$ by \eqref{constants}.
\end{proof}

\subsection{Cuts of size at least three}

If a cut of size $\ell$ has two connected sides $X,Y$, exactly
$\ell\tau(X)\tau(Y)$ spanning trees use a single cut edge.
We estimate the contribution of the remaining trees by considering
pairs of cut edges.

For a graph $X$ with positive edge weights, write $L_X$ for the
weighted Laplacian and $\tau(X)$ for the sum of the products of
edge weights over its spanning trees. For connected $X$ the
weighted matrix-tree theorem~\cite[Theorem~2.1(i)]{CXY} gives
\begin{equation}\label{matrix-tree}
  \det(L_X|_{\one^\perp})=|V(X)|\tau(X),
\end{equation}
where $\one$ is the all-ones vector. Write $\one_S$ for the indicator
of $S$ and $e_v$ for the coordinate vector at $v$.

Write the cut edges as $x_i y_i$ with $x_i$ in $X$ and $y_i$
in $Y$, and let $J$ be the number of unordered pairs of disjoint
cut edges.

\begin{lemma}\label{cut-count}
Let $G$ be any connected simple graph of maximum degree at most
$d$. If both sides $X,Y$ of the cut are connected, then
\begin{equation}\label{cut}
 \frac{\tau(G)}{\tau(X)\tau(Y)}
 \ge \ell\left(1+\frac1d\right)^{\ell-1}
          \left(1+\frac1{d+1}\right)^{2J/\ell}.
\end{equation}
\end{lemma}

\begin{proof}
Let $Z$ have columns $b_i=e_{x_i}-e_{y_i}$, and let $L^+$ be the
inverse of $L_G$ on $\one^\perp$, extended by zero on the constants.
Put $P=I-Z^\top L^+Z$. If each cut edge has weight $t$ and the
remaining edges have weight one, the weighted tree count satisfies
\[
 \frac{\tau_t}{\tau(G)}
 =\det\bigl(I-(1-t)Z^\top L^+Z\bigr)=\det\bigl(P+t(I-P)\bigr)
\]
by \eqref{matrix-tree} and the matrix determinant lemma.
Since $L_G\one_{V(X)}=Z\one$, we have $P\one=0$.
The determinant is positive for $0<t\le1$, so $P$ has no negative
eigenvalue. Its zero eigenvalue is simple, since the coefficient
of $t$ is $\ell\tau(X)\tau(Y)/\tau(G)>0$. Thus
\[
 \det(P|_{\one^\perp})=\frac{\ell\tau(X)\tau(Y)}{\tau(G)}.
\]
The unit vectors $u_{ij}=(e_i-e_j)/\sqrt2$ satisfy
$\sum_{i<j}u_{ij}u_{ij}^\top=(\ell I-\one\one^\top)/2$.
Expanding in an orthonormal eigenbasis of $P$ on $\one^\perp$
and applying concavity of $\ln$ to each Rayleigh quotient gives
\[
 \ln\det(P|_{\one^\perp})
 \le\frac2\ell\sum_{i<j}\ln(u_{ij}^\top P u_{ij}).
\]
Indeed, the squared projections of the $u_{ij}$ onto each unit
eigenvector in $\one^\perp$ sum to $\ell/2$.

For $z=b_i-b_j$ let $\rho=\rho_{ij}$ be the number of positive
entries of $z$, and let $p=p_{ij}$ be the mean degree on its support.
There are $\rho$ entries of each sign, where $\rho=1$ for incident
edges and $\rho=2$ otherwise. At most $\rho^2$ edges join opposite
signs, so $z^\top L_Gz\le2\rho(p+\rho)$. By Cauchy--Schwarz,
\[
 u_{ij}^\top P u_{ij}=1-\tfrac12z^\top L^+z
 \le1-\frac{\|z\|^4}{2z^\top L_Gz}\le\frac{p}{p+\rho}.
\]
If $\rho=1$ and the two vertices are nonadjacent, we may replace
$p$ by $p-1$ in the last bound. Combining the estimates gives
\begin{equation}\label{pair-product}
 \frac{\tau(G)}{\ell\tau(X)\tau(Y)}
 \ge\prod_{i<j}\left(1+\frac{\rho_{ij}}{p_{ij}}\right)^{2/\ell}.
\end{equation}
Now $p_{ij}\le d$, and exactly $J$ of the $\binom{\ell}{2}$ pairs
have $\rho_{ij}=2$. Since $1+2/d=(1+1/d)(1+1/(d+1))$,
the exponent of $1+1/d$ is $2\binom{\ell}{2}/\ell=\ell-1$,
which gives \eqref{cut}.
\end{proof}

The proof of Lemma~\ref{cut-count} remains valid for every
integer $d\ge1$ and also confirms a second conjecture of
Robson~\cite[Conjecture~2]{Robson}. Let $G'$ be obtained
from a connected graph $G$ by joining a new vertex $v$ to
$c$ distinct vertices of $G$, where $1\le c\le d$ and
$\Delta(G')\le d$. Applying \eqref{cut} to $G'$ with
$X=\{v\}$ and $Y=G$, we have $\ell=c$ and $J=0$, and hence
\[
 \frac{\tau(G')}{\tau(G)}
 \ge c\left(1+\frac1d\right)^{c-1}.
\]
As observed by Robson~\cite[Section~3.2]{Robson},
equality holds when $G=K_d$.

Returning to the minimum counterexample $H$, we have
$\delta(H)\ge3$ by Lemma~\ref{lem:two-cut}, so $n_2(H)=0$.
If both sides are connected and bridgeless, then \eqref{split}
and \eqref{cut} yield
\begin{equation}\label{eq:boosted-cut}
 F(H)\ge C(\ell,J)-aq,
\end{equation}
where $q$ is taken for the partition into $X,Y$ and
\[
 b_d=\gamma-\ln\frac{d+1}d,\qquad
 C(\ell,J)=\ln\ell-(\ell-1)b_d+\frac{2J}{\ell}\ln(1+1/(d+1)).
\]

For a nontrivial cut let $r$ be the maximum number of cut edges
at one vertex. Then
\begin{equation}\label{disjoint}
 J\ge\max\left\{\ell-2,\;(\ell-r)(r-1)
 +\one_{\{\ell>2r\}}(\ell-r-2),\;
 \frac{\ell(\ell+1-2r)}2\right\}.
\end{equation}
Indeed, each cut edge meets at most $2(r-1)$ others. Each edge
outside a star of size $r$ misses at least $r-1$ of its edges.
This gives $(\ell-r)(r-1)\ge\ell-2$ when $2\le r<\ell$.
Here $r<\ell$ by $2$-connectivity, and for $r=1$ all pairs are
disjoint. The same argument applies to any bipartite graph whose
edges do not form a star. If $\ell>2r$, the $\ell-r$ edges outside
the star therefore contribute at least $\ell-r-2$ further pairs.

\begin{lemma}\label{lem:cut-values}
The function $C$ satisfies
\[
 C(3,3)>2a,\qquad
 C(\ell,0)>a\quad(3\le\ell\le k-1).
\]
If a nontrivial cut has size $k\le\ell<s$ and
$r\le\lfloor d/2\rfloor$, then $C(\ell,J)>\varepsilon$.
\end{lemma}
\begin{proof}
For fixed $\ell$, $C(\ell,J)$ increases with $J$. For nontrivial
cuts we have $J\ge\ell-2$ by \eqref{disjoint}. Since $C(x,0)$
and $C(x,x-2)$ are concave for $x>0$, we need only check the
endpoints of the relevant intervals.

For $5\le d\le26$ we use a better bound on $J$ at $\ell=s-1$.
Let $J_0$ be the minimum of the right side of \eqref{disjoint}
at $\ell=s-1$ over $1\le r\le\lfloor d/2\rfloor$.
Substituting Table~\ref{params} and using \eqref{logseries}
gives the following strict lower bounds.
\[
\begin{array}{c|ccccc}
d&C(3,0)-a&C(3,3)-2a&C(k-1,0)-a&
 C(s-2,s-4)-\varepsilon&C(s-1,J_0)-\varepsilon\\ \hline
5\text{--}15 &0.030&0.026&0.011&0.008&0.004\\
16\text{--}26&0.307&0.141&0.001&0.057&0.029
\end{array}
\]
The first three columns give $C(3,3)>2a$ and, by concavity,
$C(\ell,0)>a$ on $[3,k-1]$. Since $C(3,1)>a>\varepsilon$, the
fourth column gives $C(\ell,\ell-2)>\varepsilon$ on $[3,s-2]$.
The last column covers $\ell=s-1$ under the stated restriction on $r$.

For $d\ge27$ we can use $J\ge\ell-2$ throughout. Put
$L=\ln(d+1)$. Since $a=0.28$ and $g<0.124$, the left endpoint
satisfies $C(3,3)\ge C(3,0)>\ln3-4g>2a$. For the right endpoints
put $x=0.47(d+1)$ and $y=(d+4)/2$, so $k-1\le x$ and $s-1\le y$.
Using $\ln(d-1)<L$ and $\ln(1-z)\le-z-z^2/2$ for $0<z<1$
in \eqref{logbase} gives
\begin{equation}\label{scale}
 (x-1)\bigl((d+1)b_d-2L+1.56\bigr)
 \le (x-1)\left(\frac{2L-1.68}{d-2}-\frac1{2(d+1)}\right)
 <0.98L-1.04 ,
\end{equation}
since $(x-1)/(d-2)<0.49$ and $(x-1)/(2d+2)>0.217$.
It follows that
\[
 C(x,0)>\ln0.47+0.7332+0.06L+\frac{1.02L-0.52}{d+1}.
\]
Writing $f(d+1)$ for the right side, we see that
$z^2f'(z)=0.06z+1.54-1.02\ln z$ increases for $z\ge28$
and changes sign between $34$ and $35$. Hence
$f(d+1)\ge\min\{f(34),f(35)\}>0.2802>a$.

For the other endpoint, use $(y-1)/(x-1)<1.2$ in \eqref{scale}.
Since $\ln(1+z)\ge z/(1+z)$ for $z>0$, we have
$(d+1)\ln(2y/(d+1))>2.7$ and
$2(d+1)(y-2)\ln(1+1/(d+1))/y>1.6$.
Together with $(d+1)\varepsilon<0.32$ these give
\begin{align*}
 C(y,y-2)-\varepsilon
 &>0.78-\ln2+
 \frac{2.7+1.6-0.32-(L-0.78)-1.2(0.98L-1.04)}{d+1}\\
 &>0.08+\frac{6-2.2L}{d+1}>0,
\end{align*}
as $0.08z+6-2.2\ln z$ is positive and increasing for $z\ge28$.
Concavity now gives both assertions.
\end{proof}

We now apply these estimates to the cuts of $H$. Recall from
Table~\ref{params} that
$4\le k\le d-1$, $k\le h\le s$, $h\ge s-1$ and
$(d+1)\varepsilon\le0.42$.

For $\varnothing\ne U\subsetneq V(X)$ let $\partial_X U$ be the
boundary of $U$ within $X$. Counting edges gives
\begin{equation}\label{eq:boundary-sum}
 |\partial U|+|\partial(V(X)\setminus U)|=\ell+2|\partial_X U|.
\end{equation}
If $\ell$ is the minimum cut size, then $|\partial_X U|\ge\ell/2$.
Since $\ell\ge3$, both sides of a minimum cut are connected and
bridgeless.

\begin{lemma}\label{lem:minimum-cut}
The graph $H$ is $k$-edge-connected.
\end{lemma}
\begin{proof}
Suppose first that a cut has size three. It is a minimum cut.
Each vertex of internal
degree two must meet a cut edge. Thus a nonsingleton side can
contribute to $q$ only if the three edges have distinct ends
of degree three in $H$ on that side, in which case it contributes
one. A singleton also contributes one. If $q=0$, then
\eqref{eq:boosted-cut} gives $F(H)\ge C(3,0)>a>\varepsilon$.

If $q>0$, then $H$ has a vertex of degree three, so
$A\ge d-3\ge2$ and $F(H)\le0$. This excludes $q=1$, since
$C(3,0)-a>0$. Hence $q=2$. If both sides are nonsingletons,
all three pairs are disjoint and $F(H)\ge C(3,3)-2a>0$.
Otherwise the singleton has three neighbours of degree three.
For every pair of cut edges the
common end cancels, so $\rho_{ij}=1$ and $p_{ij}=3$.
By \eqref{pair-product} the tree count ratio is at least
$3(1+1/3)^2=16/3$. Since $\gamma+2a<\tfrac32\ln2$ and $a\ge0.21$,
\eqref{split} gives
\[
 F(H)\ge\ln(16/3)-2\gamma-2a>0.42-\ln(3/2)>0,
\]
again a contradiction.

Now let $\ell\ge4$ be the minimum cut size. Since $\delta(H)\ge\ell$,
each vertex of internal degree two meets at least $\ell-2$ cut
edges. There are at most $\ell/(\ell-2)\le2$ such vertices on
either side, so $q$ counts only singleton sides. If $\ell<k$,
then $C(\ell,0)>a$. For $q=0$ this gives $F(H)>\varepsilon$,
while for $q=1$ we have $A\ge d-\ell\ge2$ and $F(H)>0$.
Thus $\ell\ge k$.
\end{proof}

\begin{lemma}\label{lem:boosted}
For every nonempty proper subset $S$ of $V(H)$ put
$i=\min\{|S|,n-|S|\}$. Then
\begin{equation}\label{boundary}
 |\partial S|\ge
 \begin{cases}
 k & i=1,\\
 h & i=2\text{ or }(d,i)=(5,3),\\
 s & \text{otherwise}.
 \end{cases}
\end{equation}
\end{lemma}
\begin{proof}
By Lemma~\ref{lem:minimum-cut}, $\delta(H)\ge k$. Two vertices
therefore have at least $2k-2\ge h$ edges to their complement.
If $d=5$, three vertices have at least $3k-6=6=h$ such edges.

Suppose the last bound fails, and choose a violating cut of
least size $\ell$, with sides $X$ and $Y$. A smaller nontrivial
cut would have size at most $s-2<h$, so the bounds just proved
would exclude a side of order two and, for $d=5$, a side of
order three. It too would violate the last bound. Thus $\ell$
is the minimum size of a nontrivial cut, and
$k\le\ell<s$.
Since $|V(X)|\ge3$, at least one of the two sets on the
left of \eqref{eq:boundary-sum} has at least two vertices, hence
boundary size at least $\ell$. The other has boundary size at
least $k$. Therefore $|\partial_X U|\ge k/2\ge2$, and similarly
in $Y$. Both sides are connected and bridgeless.

As each side has at least three vertices, moving any single vertex
across the cut leaves a nontrivial cut. By minimality, each vertex
has at least as many neighbours on its own side as across the cut.
Hence $r\le\lfloor d/2\rfloor$, and Lemma~\ref{lem:cut-values}
gives $C(\ell,J)>\varepsilon$. By \eqref{eq:boosted-cut} and
\eqref{eq:counterexample}, $q>0$.

We may assume that $X$ contributes to $q$. At least three vertices have
degree two in $X$. Each meets at least $k-2$ cut edges and at most
two, since moving it cannot decrease the cut. Hence $k=4$ and
each of these vertices has degree four in $H$.
Thus $d\in\{5,6\}$ and $6\le\ell<s=7$. These three vertices
account for all six cut edges, so $A\ge3(d-4)$. The same argument
applies if $Y$ contributes to $q$. Hence $q\in\{1,2\}$.

When $d=5$, the three cut endpoints in $X$ are pairwise
nonadjacent. Indeed, $|V(X)|\ge4$ in this case. Moving two
adjacent endpoints to $Y$ would give a nontrivial cut of size
four, contrary to the minimality of $\ell$.

Let $b=d$ if $q=1$ and $b=4$ if $q=2$, so that every cut
endpoint in $Y$ has degree at most $b$ in $H$. Put
$j=\lfloor b/2\rfloor$. Of the fifteen pairs of cut edges,
three meet in $X$ and at most $3(j-1)$ meet in $Y$, since
a vertex in $Y$ is incident with at most $j$ cut edges.
For these two types of pairs and for disjoint pairs, respectively,
the bases in \eqref{pair-product} are at least
\[
 1+\frac1b,\qquad 1+\frac1{d-2},\qquad 1+\frac4{b+4}.
\]
For the second bound we used the nonadjacency refinement in the
proof of Lemma~\ref{cut-count} when $d=5$. Since the third base
is the largest, \eqref{pair-product} gives
\[
 \frac{\tau(H)}{\tau(X)\tau(Y)}
 \ge 6\left(1+\frac1b\right)
       \left(1+\frac1{d-2}\right)^{j-1}
       \left(1+\frac4{b+4}\right)^{5-j}
 >\exp(5\gamma+qa).
\]
For $(d,q)=(5,1),(5,2),(6,1),(6,2)$ the four products exceed
$28,33,21,31$, respectively, while the corresponding exponentials
are below $27,33,20,26$ by \eqref{logseries}.
Thus $F(H)>0$ by \eqref{split}, contradicting \eqref{eq:counterexample}
since $A\ge3$.
\end{proof}

\section{The order of the counterexample}\label{moments}

By Lemma~\ref{lem:boosted}, $\delta(H)\ge k\ge4$, so $n_2(H)=0$.
To exclude $n\le2d+2$, we use two estimates for the first
positive Laplacian eigenvalue. The first uses the cut sizes
in \eqref{boundary}. The second uses the complement of $H$ and
is most useful when $n$ is close to $d+1$ and $A$ is small.

Order the vertices as $v_1,\ldots,v_n$. An edge $v_pv_{p'}$ with
$p<p'$ has length $p'-p$ and crosses position $i$ if $p\le i<p'$.
For $1\le i,j<n$, let $B_{ij}$ count the edges crossing both $i$
and $j$, and put
\[
 T_{ij}=\min\{i,j\}-\frac{ij}{n}.
\]
For a function $f$ on the vertices write $f_i=f(v_i)$ and
$x_i=f_i-f_{i+1}$. Then
\begin{equation}\label{sums}
 (Bx)_i=\sum_{j=1}^i(L_Hf)_j,\qquad
 (Tx)_i=\sum_{j=1}^i f_j-\frac{i}{n}\sum_{j=1}^n f_j.
\end{equation}
In the first sum internal edges cancel, and each edge $v_pv_{p'}$
crossing $i$ contributes $\sum_{j=p}^{p'-1}x_j$. For the second
identity substitute $f_j=f_n+\sum_{\ell=j}^{n-1}x_\ell$.

Among edges crossing a given position, at most $r$ have length $r$.
Thus the sum of the lengths of any $h$ such edges is at least
$E_h$, the sum of the first $h$ terms of $1,2,2,3,3,3,\ldots$,
where each $r$ occurs $r$ times.

\begin{lemma}\label{gap}
The smallest positive eigenvalue $\lambda_2$ of $L_H$ satisfies
\[
 \frac{\lambda_2}{d+1}\ge
 \max\left\{\frac{16}{\max\{n,d+1\}^2},1-\frac{n-d-1+A}{d+1}\right\}.
\]
\end{lemma}
\begin{proof}
Order the vertices so that an eigenvector $f$ for $\lambda_2$ is
nonincreasing. Then $x\ge0$, $x\ne0$ and $f\perp\one$, so
\eqref{sums} gives $Bx=\lambda_2 Tx$. All column sums of $T$
are positive. Summing the coordinates gives
\[
 \lambda_2=\frac{\sum_{j=1}^{n-1}x_j\sum_i B_{ij}}
                     {\sum_{j=1}^{n-1}x_j\sum_i T_{ij}}
 \ge\min_{1\le j<n}\frac{\sum_i B_{ij}}{\sum_i T_{ij}}.
\]
Column $j$ of $B$ sums to the total length of the edges crossing $j$.
For $2\le j\le n-2$ at least $h$ edges cross by \eqref{boundary},
giving a sum of at least $E_h$. At either end at least $k$ edges cross
and their lengths are distinct, giving at least $k(k+1)/2$.
Column $j$ of $T$ sums to $j(n-j)/2$, at most $n^2/8$ in the
interior and exactly $(n-1)/2$ at the ends. Consequently
\[
 \lambda_2\ge\min\left\{\frac{8E_h}{n^2},\frac{k(k+1)}{n-1}\right\}.
\]
We have $E_h\ge2d+2$. Indeed, $E_h=14$ for $d=5,6$, and in general
$E_h\ge\max\{4h-10,5h-20\}$ since the total shortfalls below four
and five in the sequence are ten and twenty, respectively.
Use $4h-10$ with $h\ge(d+1)/2+3$ for $7\le d\le26$, and $5h-20$
with $h\ge(d+1)/2+2$ for $d\ge27$. The first bound follows since
$k(k+1)\ge20$ and $(n-1)(d+1)\le\max\{n,d+1\}^2$.

For the second bound, the Laplacians of $H$ and its complement
sum to $nI$ on $\one^\perp$. Thus the largest Laplacian eigenvalue
of the complement is $n-\lambda_2$. By the Anderson--Morley
bound~\cite{AM}, this is at most the sum of the two largest
complementary degrees, which is immediate if the complement has
no edges. The complementary degree at $v$ is $n-d-1+(d-d_H(v))$.
The deficiencies of any two vertices sum to at most $A$, so
$n-\lambda_2\le2(n-d-1)+A$.
\end{proof}

To pass from the smallest positive eigenvalue to the product of
all positive eigenvalues, we use a quadratic lower bound on the
logarithm. Its quadratic coefficient is determined by the function
\[
 \varphi(t)=\int_0^1\frac{y}{1+y(t-1)}\dd y
 =\frac{t-1-\ln t}{(t-1)^2}\quad(t>0,\ t\ne1).
\]
The integral shows that $\varphi$ is decreasing and $\varphi(1)=1/2$.
For each vertex $v$ put $m_v=d_H(v)+1$. Throughout this section
write $M=k+1$, so $M\le m_v\le d+1$ by Lemma~\ref{lem:boosted}.
For the eigenvalues
$0=\lambda_1<\lambda_2\le\cdots\le\lambda_n$ of $L_H$ choose
orthonormal eigenvectors $u_i$ with $u_1=n^{-1/2}\one$.
The $v$th entry and the squared norm of
$(I-L_H/m_v)e_v=\one_{N_H[v]}/m_v$ both equal $1/m_v$.
Expanding in the eigenbasis
and removing the contribution of $u_1$ gives
\begin{equation}\label{moments-id}
 \sum_{i=2}^n u_i(v)^2(1-\lambda_i/m_v)^j
   =\frac1{m_v}-\frac1n \qquad (j=1,2).
\end{equation}

\begin{lemma}\label{small}
The minimum counterexample $H$ has more than $2d+2$ vertices.
\end{lemma}
\begin{proof}
Suppose $n\le2d+2$.
Since $\lambda_i/m_v\ge\lambda_2/(d+1)$ for $i\ge2$, any
$\beta\ge\varphi(\lambda_2/(d+1))$ gives
$\ln t\ge t-1-\beta(t-1)^2$ at $t=\lambda_i/m_v$.
Multiply by $u_i(v)^2$ and sum over $i\ge2$ and $v$. Since
$\sum_{i=2}^n u_i(v)^2=1-1/n$ and $\sum_v u_i(v)^2=1$, the
left side sums to $\sum_{i=2}^n\ln\lambda_i-(1-1/n)\sum_v\ln m_v$.
The two moments in \eqref{moments-id} coincide, so \eqref{matrix-tree} gives
\[
 \ln\tau(H)\ge-\ln n+
 \left(1-\frac1n\right)\sum_v\ln m_v
 -(1+\beta)\left(\sum_v\frac1{m_v}-1\right).
\]
Since $M\le m_v\le d+1$ and $\sum_v(d+1-m_v)=A$, the chords
of $\ln x$ and $1/x$ on $[M,d+1]$ give
\[
 \sum_v\ln m_v\ge n\ln(d+1)-\frac{A}{d+1-M}\ln\frac{d+1}M,\qquad
 \sum_v\frac1{m_v}\le\frac n{d+1}+\frac{A}{(d+1)M}.
\]
On the other hand, $n_2(H)=0$, so \eqref{rank} and
\eqref{eq:counterexample} give
\[
 \ln\tau(H)\le(d-2)ng+2g-A(g-\varepsilon)-\varepsilon\min\{A,2\}.
\]
Write $r=n-d-1$ and $L=\ln(d+1)$. To isolate the contributions
of $r$ and $A$ in the comparison, set
\[
 \begin{aligned}
 K_\beta&=2L-2+\ln\frac{d+1}{d-1}-\beta,\\
 W_\beta&=(d+1)(g-\varepsilon)
   -\frac{2d+1}{2(d+1-M)}\ln\frac{d+1}{M}
   -\frac{1+\beta}{M},\\
 Q_i&=(d+1)\left(2g-\ln\frac{d+1}{d-1}-i\varepsilon\right)
       \qquad(i=1,2).
 \end{aligned}
\]
Subtract $(d-2)ng$ from both bounds and multiply by $d+1$.
By \eqref{logbase}, $(d+1)(L-(d-2)g)=2L+\ln((d+1)/(d-1))$.
The terms independent of $A$ in the lower bound thus sum to
$(d+1)\ln((d+1)/(d-1))+r(K_\beta+1)-(d+1)\ln(1+r/(d+1))$.
Collecting the terms in $A$ gives
\[
 \begin{aligned}
 rK_\beta+AW_\beta
 &+A\left(\frac1n-\frac1{2d+2}\right)\frac{d+1}{d+1-M}\ln\frac{d+1}{M}\\
 &+r-(d+1)\ln\left(1+\frac r{d+1}\right)\le Q_{\min\{A,2\}}.
 \end{aligned}
\]
Since $n\le2d+2$, the inequalities $1-1/x\le\ln x\le x-1$
give the necessary condition
\begin{equation}\label{moment-target}
 rK_\beta+AW_\beta+A\left(\frac1n-\frac1{2d+2}\right)
 \le Q_{\min\{A,2\}}.
\end{equation}
We use the two spectral bounds in Lemma~\ref{gap} together.
Put $t=r+A$ and $t_*=d+1-4/(d+1)$. We may take
\[
 \beta(t)=\varphi\left(\max\left\{\frac4{(d+1)^2},
            1-\frac t{d+1}\right\}\right).
\]
This function is constant for $t\ge t_*$ and is bounded above by
\[
 b=\begin{cases}
 \varphi(4/(d+1)^2)&5\le d\le15,\\
 2L-2.25&d\ge16.
 \end{cases}
\]
Indeed, for $0<x\le4/17^2$,
\[
 \varphi(x)+1+\ln x\le\frac{2x\ln(1/x)}{(1-x)^2}<0.13,
\]
since the fraction increases on this interval. Thus for $d\ge16$,
$\varphi(4/(d+1)^2)<2L-\ln4-0.87<2L-2.25$.

For fixed $t=r+A$, the expression $rK_{\beta(t)}+AW_{\beta(t)}$
is affine in $r$. When $r,A\ge1$, its minimum is therefore attained
at $r=1$ or $A=1$. When $r=0$, the expression reduces to
$tW_{\beta(t)}$. We shall use the following estimates.
\begin{equation}\label{order-first}
 \begin{aligned}
 0<K_b<\tfrac12,\quad W_b>0,\quad
 d\min\{K_b,W_b\}&>Q_2,\qquad (t_*-1)K_b+W_b>Q_1,\\
 K_{0.65}+W_{0.65}&>Q_1,\qquad 4W_1>Q_2.
 \end{aligned}
\end{equation}
For $5\le d\le15$, substitution using \eqref{logseries} gives
$0.33<K_b<0.41$ and $W_b>0$. The last four inequalities hold
with margins exceeding $0.048$, $0.088$, $0.16$ and $0.23$,
respectively.
For $d\ge16$, we have
\begin{align*}
 0.25+2/(d+1)&\le K_b<0.38,\\
 W_b&\ge L-0.28-1.425-\frac{2L-1.25}{0.47(d+1)+1}>L-2.20>0.38,\\
 Q_1&<2L-1.89,\qquad Q_2<2L-2.17.
\end{align*}
Indeed, $K_b=0.25+\ln((d+1)/(d-1))$. For $W_b$, use
$(d+1)(g-\varepsilon)=L-0.28+(\ln(d-1)-0.84)/(d-2)>L-0.28$
and $M\ge0.47(d+1)+1$. The function $-\ln x/(1-x)$ decreases
on $(0,1)$ and is less than $1.425$ at $0.47$. The fraction in
the bound on $W_b$ decreases from a value below $0.492$.
For $Q_i$ use $(d+1)\ln((d+1)/(d-1))\ge2$,
$2\ln(d-1)/(d-2)<0.39$ and $(d+1)\varepsilon\ge0.28$.
Now $W_b>K_b$ and $t_*>d$. Thus the first two comparisons
with $Q_i$ follow from $d(0.25+2/(d+1))>2L-1.89$, which holds
at $d=16$ and has increasing margin. The other two follow from
$K_{0.65}>2L-2.65$ and $W_{0.65}>W_1>L-1.94$.

Suppose $r<0$. Simplicity gives $A\ge -nr=n(d+1-n)\ge d$.
Since $1/n-1/(2d+2)>1/(2n)$ and $K_b<1/2$, the left side
of \eqref{moment-target} with $\beta=b$ exceeds $AW_b>Q_2$,
a contradiction.

We may thus assume $r\ge0$. Write $K=K_{\beta(t)}$ and
$W=W_{\beta(t)}$. Both are positive by \eqref{order-first}.
On $[2,t_*]$ the function
\[
 \beta(t)=\int_0^1\frac{y}{1-ty/(d+1)}\dd y
\]
is increasing and convex. Its product with any nonnegative
nondecreasing affine function of $t$ is convex on this interval.
Consequently the three functions
\[
 (t-1)K+W,\qquad K+(t-1)W,\qquad tW
\]
are concave there, since in each case the coefficient of $-\beta(t)$
is nonnegative, affine and nondecreasing. All three increase
for $t\ge t_*$.

If $r\ge1$, then $t\ge2$ and $rK+AW$ lies between the first
two functions. At $t=2$ both exceed $Q_1$, since
$\beta(2)\le\varphi(2/3)<0.65$. At $t=t_*$ the first exceeds
$Q_1$ and the second is at least $t_*\min\{K_b,W_b\}>Q_2$,
by \eqref{order-first}. Hence the first exceeds $Q_1$ throughout
and the second exceeds $Q_2$. When $A=1$ we have exactly the
first function. When $A\ge2$ both exceed $Q_2$.
Either conclusion contradicts \eqref{moment-target}.

Finally, if $r=0$, then $H$ is obtained from $K_{d+1}$ by deleting
at least two edges, so $t=A\ge4$. At $t=4$ we have
$\beta(4)\le\varphi(1/3)<1$, and at $t=t_*$ we have
$\beta(t_*)\le b$. Thus $tW>Q_2$ at both endpoints by
\eqref{order-first}, and hence for all $t\ge4$, a final
contradiction.
\end{proof}

\section{Spanning trees and weighted paths}\label{finitepath}

For $n>2d+2$ we keep the logarithmic remainder in integral form
and estimate it at each vertex by comparison with a weighted path.
Fix $v\in V(H)$ and put $S=N_H[v]$ and $m=m_v=|S|$. By
Lemmas~\ref{lem:boosted} and~\ref{small}, $k+1\le m\le d+1<n/2$.
For $\sigma>0$ put
\[
 V_v(\sigma)=\one_S^\top(L_H+\sigma I)^{-1}\one_S-\frac{m^2}{n\sigma},
 \qquad
 J_v=\int_0^\infty\frac{V_v(\sigma)}{(m+\sigma)^2}\dd\sigma.
\]

Subtracting $m^2/(n\sigma)$ removes the contribution of the constant
eigenvector. We claim that
\begin{equation}\label{identity}
 \ln\tau(H)=-\ln n+\sum_{v\in V(H)}
  \left(\ln m_v-\frac1{m_v}+\frac{1-\ln m_v}{n}-J_v\right).
\end{equation}
Indeed, for $\lambda>0$, partial fractions give
\[
 \ln\lambda=\ln m-\frac{m-\lambda}{m}
 -\int_0^\infty\frac{(m-\lambda)^2}
 {(m+\sigma)^2(\lambda+\sigma)}\dd\sigma .
\]
Since $(mI-L_H)e_v=\one_S$, we have
\[
 V_v(\sigma)=\sum_{i=2}^n\frac{(m-\lambda_i)^2u_i(v)^2}{\lambda_i+\sigma}.
\]
Thus, multiplying the expansion of $\ln\lambda_i$ by $u_i(v)^2$
and summing over $i\ge2$ gives a remainder of $-J_v$. The first
two terms contribute $(1-1/n)\ln m-(1/m-1/n)$ by
\eqref{moments-id}. Summing over $v$ and using the matrix-tree
theorem gives \eqref{identity}.

Since $J_v$ enters \eqref{identity} with a minus sign, we seek
an upper bound on $V_v(\sigma)$. Give each edge of the path $P_n$
weight $t>0$ and replace $S$ by $[m]=\{1,\ldots,m\}$.
Write $L_{P_n}$ for the unweighted path Laplacian and $w_j$
for the difference between entries $j$ and $j+1$ of
$(tL_{P_n}+\sigma I)^{-1}\one_{[m]}$.
For the natural order of the path, the weighted analogue of
$B$ is $tI$. Since the first $j$ entries of $\one_{[m]}$ sum
to $\min\{j,m\}$, subtracting $jm/n$ gives $T_{jm}$.
Thus \eqref{sums} gives
\[
 (tI+\sigma T)w=Te_m .
\]
Subtracting consecutive equations of the original system gives,
with $w_0=w_n=0$,
\[
 t(2w_j-w_{j-1}-w_{j+1})+\sigma w_j=\one_{\{j=m\}}
 \qquad(1\le j<n).
\]
Write $\sigma=t(1-u)^2/u$ with $0<u<1$ and let $\theta=-\ln u$.
Since $2+\sigma/t=2\cosh\theta$, the tridiagonal inverse
formula~\cite[Theorem~2.8]{Meurant} gives
\begin{equation}\label{profile}
 w_j=\frac{\sinh(\theta\min\{j,m\})\sinh(\theta(n-\max\{j,m\}))}
 {t\sinh\theta\,\sinh(n\theta)} .
\end{equation}
In particular, $w$ is positive, increasing up to $m$ and decreasing
thereafter.

The next lemma reduces the comparison to an entrywise inequality
for the single vector $w$ given by \eqref{profile}.

\begin{lemma}\label{dom}
If $Bw\ge tw$ entrywise for every ordering of $V(H)$, then
\[
 \sigma V_v(\sigma)\le m-\frac{m^2}{n}-tw_m .
\]
\end{lemma}
\begin{proof}
Order the vertices by nonincreasing entries of
$f=(L_H+\sigma I)^{-1}\one_S$, breaking ties arbitrarily, and put
$x_j=f_j-f_{j+1}\ge0$.
Since $\sum_j f_j=m/\sigma$, the identities in \eqref{sums} give
\begin{align*}
 ((B+\sigma T)x)_j
 &=|S\cap\{v_1,\ldots,v_j\}|-\frac{jm}{n}
 \le\min\{j,m\}-\frac{jm}{n}=(Te_m)_j,\\
 (Tx)_m&=\sum_{j=1}^m f_j-\frac{m^2}{n\sigma}
 \ge\one_S^\top f-\frac{m^2}{n\sigma}=V_v(\sigma).
\end{align*}
The last inequality uses the fact that the first $m$ entries of $f$
have the largest possible sum. Using $Bw\ge tw$, symmetry of $B,T$
and nonnegativity of $x,w$, we obtain
\begin{align*}
 V_v(\sigma)&\le x^\top Te_m=x^\top(tI+\sigma T)w\\
 &\le x^\top(B+\sigma T)w=w^\top(B+\sigma T)x
 \le w^\top Te_m=(Tw)_m .
\end{align*}
The $m$th equation defining $w$ gives
$\sigma(Tw)_m=T_{mm}-tw_m=m-m^2/n-tw_m$.
\end{proof}

To choose $t$ in Lemma~\ref{dom}, consider
\begin{equation}\label{cutweight}
 \omega_j=\frac{(Bw)_j}{w_j}
 =\sum_{\substack{v_pv_{p'}\in E(H)\\p\le j<p'}}
   \ \sum_{i=p}^{p'-1}\frac{w_i}{w_j}.
\end{equation}
The factor $1/t$ in \eqref{profile} cancels, so for a fixed
ordering $\omega_j$ depends on $t$ and $\sigma$ only through $u$.
We seek a lower bound $\omega_j\ge m\psi_m(u)$ valid for every
position $j$ and every ordering. Taking $t=m\psi_m(u)$ will then
give $Bw\ge tw$.

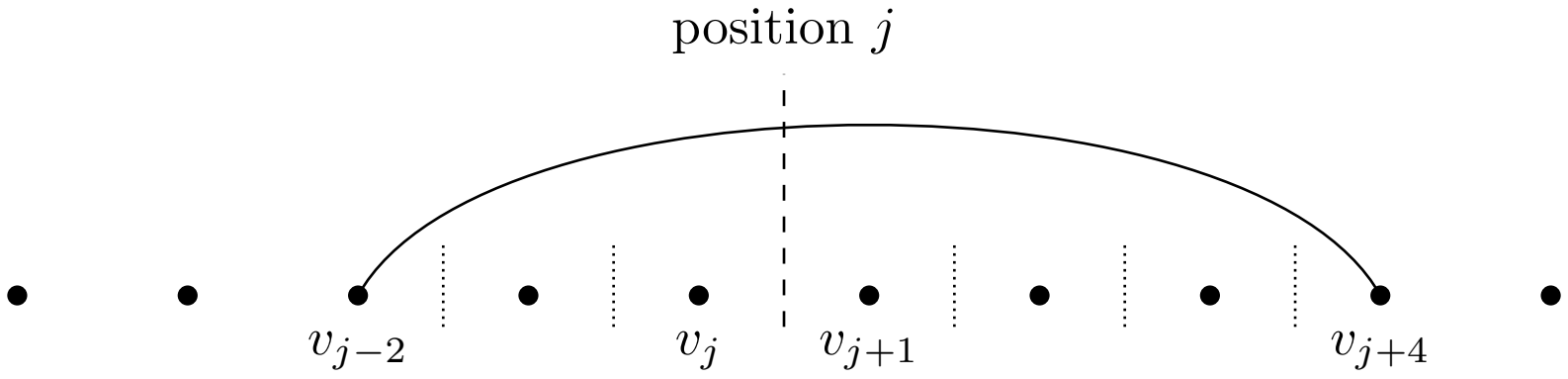
\begin{figure}[htbp]
\centering
\begin{tikzpicture}[x=1.14cm,y=1cm,line width=.5pt,font=\small]
 \foreach \i in {0,...,9}{\fill (\i,0) circle(1.9pt);}
 \foreach \x in {2.5,3.5,5.5,6.5,7.5}
    \draw[densely dotted] (\x,-.21)--(\x,.35);
 \draw[dashed] (4.5,-.21)--(4.5,1.48) node[above] {position $j$};
 \draw (2,0) .. controls (2.75,1.52) and (7.25,1.52) .. (8,0);
 \node[below=3pt] at (2,0) {$v_{j-2}$};
 \node[below=3pt] at (4,0) {$v_j$};
 \node[below=3pt] at (5,0) {$v_{j+1}$};
 \node[below=3pt] at (8,0) {$v_{j+4}$};
\end{tikzpicture}
\caption{The edge $v_{j-2}v_{j+4}$ crosses position $j$, two positions
to its left and three to its right.}
\label{fig:offsets}
\end{figure}

Each edge crossing $j$ contributes one at $j$ itself. To improve
on the cut size, we also count the other positions crossed by
the edge. Put $q=\min\{j,n-j\}$.
Call the direction towards the nearer end \emph{outward} and the
other \emph{inward}, choosing either end in a tie. For each
crossing edge let $a,b$ count the additional positions it crosses
in the outward and inward directions, respectively. These
\emph{offsets} determine the edge uniquely, since $H$ is simple.
In Figure~\ref{fig:offsets}, $(a,b)=(2,3)$ when the
outward direction is to the left.

We first bound how much the weight can decrease as we move
away from $j$. For each positive integer $J$ set $z_i(J)=0$
for $i\ge J$ and
\begin{equation}\label{weight}
 z_i(J)=u^i-(i/J)u^J \qquad(0\le i<J).
\end{equation}
If $J\le\min\{q,m\}$, any position $i$ steps from $j$ has weight
at least $z_i(J)w_j$. It suffices to consider $i<J$. On a descent
from a position at distance $p>i$ from the end towards which we
move, the ratio of the weights after and before $i$ steps is
\[
 \frac{\sinh((p-i)\theta)}{\sinh(p\theta)}
 =u^i-u^p\frac{\sinh(i\theta)}{\sinh(p\theta)} .
\]
This ratio increases with $p$ and decreases with $i$. Any descent
starts at $j$ or, after an initial ascent, at $m$. Both positions
are at distance at least $J$ from either end since $n>2m$.
The descent lasts at most $i$ steps, so the ratio for the entire
move is at least the displayed ratio with $p=J$. This is at least
$z_i(J)$ since $\sinh x/x$ is increasing for $x>0$.
For fixed $J$, the numbers $z_i(J)$ decrease weakly with $i$.

If $q<m$, the inward distance to the peak is $m-q$ from the
left or $n-m-q\ge m-q$ from the right. For $1\le i\le m-q$
the relative weight after $i$ inward steps is therefore
$\sinh((q+i)\theta)/\sinh(q\theta)\ge 1+i/q$.

For integers $J,r\ge1$ put
\[
 \begin{aligned}
 P(J,r)&=r+\sum_{i=1}^4\left(r-\binom{i+1}{2}\right)_+z_i(J),\\
 Q(J,r)&=P(J,r)+(r-J)_+\left(1+\frac1J-z_1(J)\right).
 \end{aligned}
\]

\begin{lemma}\label{ordered-bound}
If at least $r$ edges cross $j$, then $\omega_j\ge P(J,r)$
for $1\le J\le\min\{q,m\}$. If $q<m$, then also
$\omega_j\ge Q(q,r)$.
\end{lemma}
\begin{proof}
Choose $r$ crossing edges. An edge with offsets $(a,b)$ contributes
at least $1+\sum_{i=1}^{a+b}z_i(J)$, since
$\sum_{i=1}^b z_i(J)\ge\sum_{i=a+1}^{a+b}z_i(J)$.
At most $\binom{i+1}{2}$ offset pairs satisfy $a+b<i$, and each
occurs at most once. Summing over the edges and retaining the
first four terms after the initial one gives $P(J,r)$.

When $q<m$, take $J=q$. At most $q$ of the edges have $b=0$,
since $0\le a<q$. For each edge with $b>0$ the first inward step
contributes at least $1+1/q$ in place of $z_1(q)$. Adding this
gain to the preceding estimate gives $Q(q,r)$.
\end{proof}

We choose the comparison weight in terms of the local parameter
$m=d_H(v)+1$. For $5\le m\le27$ let $k_m,s_m$ be the entries of
Table~\ref{params} for degree $\max\{5,m-1\}$, with $s_m$ capped
at $16$. The table gives $k_m\le k$ and $s_m\le s$ even when
$d\ge27$. Set $r=6$ for $m=5,6$ and $r=\max\{2k_m-2,s_m\}$
otherwise. Define
\[
 \psi_m(u)=\min\left\{\frac{11}5,\frac{Q(k_m-1,r)}m,
            \frac{Q(k_m,s_m)}m,\frac{P(k_m+1,s_m)}m\right\}.
\]
For $m\ge28$ put $D_4(13)=\sum_{i=0}^4 z_i(13)$ and set
\[
 \psi_m(u)=\min\left\{\frac{11}5,\frac{P(13,16)}{28},
                                 \frac{D_4(13)}2\right\}.
\]

\begin{lemma}\label{common}
For every ordering and every $1\le j<n$, we have
$\omega_j\ge m\psi_m(u)$.
\end{lemma}
\begin{proof}
First suppose $q\le k-2$. By the minimum degree bound, each vertex on
the smaller side has at least $k-q+1$ cut edges with distinct
inward offsets. The $(b+1)$st smallest offset is at least $b$.
Counting $j$ and the first $b$ inward positions on the corresponding
edge for $0\le b\le k-q<m-q$ gives
\[
 \omega_j\ge q\sum_{b=0}^{k-q}\left(1+\sum_{i=1}^b(1+i/q)\right)
 =\frac{(k-q+1)(k-q+2)(k+2q)}6 .
\]
By log-concavity in $q$ the minimum on $[1,k-2]$ occurs at
an endpoint. Of the values $k(k+1)(k+2)/6$ and $6k-8$,
the latter is smaller
and is at least $11(d+1)/5$ by Table~\ref{params} for $d\le26$
and by $k\ge0.47(d+1)$ for $d\ge27$.

Suppose now that $q\ge k-1$ and $m\le27$. Then $q\ge k_m-1$.
At least $s_m$ edges cross by \eqref{boundary}, except possibly
when $d=5$ and $q=3$, in which case $m\le6$ and $q=k_m-1$.
If $q=k_m-1$, each vertex on the smaller side has at least two
cut edges, so at least $r$ edges cross, including in the exception.
Apply Lemma~\ref{ordered-bound} with $Q(q,r)$ for $q=k_m-1$,
$Q(q,s_m)$ for $q=k_m$ and $P(k_m+1,s_m)$ for $q\ge k_m+1$.
In the first two cases $q<m$.

Finally, if $m\ge28$ and $q\ge k-1$, then $d\ge27$, $q\ge13$
and at least $s\ge m/2+2$ edges cross. Since $P(13,r)$ has
constant increment $D_4(13)$ for $r\ge10$, Lemma~\ref{ordered-bound}
gives
\[
 \frac{\omega_j}m\ge\frac{P(13,16)+(s-16)D_4(13)}m
 \ge\frac{28}m\frac{P(13,16)}{28}
   +\left(1-\frac{28}m\right)\frac{D_4(13)}2
 \ge\psi_m(u).
\]
\end{proof}

Each $\psi_m$ is positive and continuous on $[0,1]$.
For $0<x<1$ put $\xi(x)=(1-x)^2/x$ and
$\alpha(x)=m\psi_m(x)\xi(x)$.
The function $\alpha$ is continuous with endpoint limits
$+\infty$ and $0$, so for each $\sigma>0$ the equation
$\alpha(u)=\sigma$ has a largest solution. Choosing this root
ensures that $\alpha(x)<\sigma$ for $u<x<1$ without assuming
monotonicity of $\alpha$. Thus
\begin{equation}\label{choice}
 t=m\psi_m(u),\qquad \sigma=t\xi(u),\qquad
 t\le t_0:=11(d+1)/5 .
\end{equation}
By Lemma~\ref{common}, this choice gives $Bw\ge tw$ for every
ordering of $V(H)$, as required in Lemma~\ref{dom}.

\section{The path integral and the proof of Proposition~\ref{strong}}\label{integrals}

We first separate the dependence on $n$ from an integral
involving only $m$. Keeping the contribution of the far
end of the path gives a negative term in the bound on $J_v$
which, after summation in \eqref{identity}, offsets $-\ln n$.

Write $H_j=\sum_{i=1}^j1/i$,
$O_m=\sum_{i=1}^m1/(2i-1)$ and
\[
 S_m(x)=\sum_{i=1}^m x^{2i-1},\qquad
 \dd\nu_m(x)=\frac{S_m'(x)}m\dd x,\qquad
 \mathcal R(y,z)=\ln(y+z)-\frac{z}{y+z}.
\]
Since $S_m(1)=m$ and $S_m(0)=0$, $\nu_m$ is a probability measure
on $[0,1]$.

\begin{lemma}\label{combined}
With $m=m_v$ we have
\begin{equation}\label{combined-est}
 \begin{aligned}
 mJ_v\le 2H_{2m}-2+\frac{O_m}m-\frac mn\ln\frac{mn^2}{t_0}+\int_0^1\mathcal R\left((1-x)^2,\frac{x}{\psi_m(x)}\right)\dd\nu_m(x).
 \end{aligned}
\end{equation}
\end{lemma}
\begin{proof}
Using $u^m\sinh(m\theta)/\sinh\theta=S_m(u)$ and
$\sinh((n-m)\theta)=u^m\sinh(n\theta)-u^n\sinh(m\theta)$
in \eqref{profile} gives
\[
 tw_m=S_m(u)-u^n\frac{\sinh^2(m\theta)}{\sinh\theta\,\sinh(n\theta)} .
\]
Since $n>2m$ and $\sinh x/x$ increases on $(0,\infty)$,
$\sinh(n\theta)\ge(n/(2m))\sinh(2m\theta)$. Hence
\[
 \frac{\sinh^2(m\theta)}{\sinh\theta\,\sinh(n\theta)}
 \le \frac{m\tanh(m\theta)}{n\sinh\theta}\le\frac{m^2}n.
\]
Let $z\in(0,1)$ satisfy $t_0\xi(z)=\sigma$. Since $t\le t_0$,
we have $\xi(u)=\sigma/t\ge\xi(z)$, so $u\le z$ by monotonicity of $\xi$. Thus
$tw_m\ge S_m(u)-(m^2/n)z^n$, and Lemma~\ref{dom} gives
\[
 \sigma V_v(\sigma)\le m-S_m(u)-\frac{m^2}{n}(1-z^n).
\]
To integrate in $\sigma$, write $m-S_m(u)=\int_u^1 S_m'(x)\dd x$.
Our choice of the largest root ensures that
$[u,1)\subseteq\{x:\alpha(x)\le\sigma\}$. For the subtracted term
we use the exact identity $\{x:t_0\xi(x)\le\sigma\}=[z,1)$ on
$(0,1)$. Consequently
\[
 m-S_m(u)\le\int_0^1\one_{\{\alpha(x)\le\sigma\}}S_m'(x)\dd x,\qquad
 \frac{1-z^n}n=\int_0^1\one_{\{t_0\xi(x)\le\sigma\}}x^{n-1}\dd x.
\]
For $y>0$ put
\[
 h_m(y)=m^2\int_y^\infty\frac{\dd\sigma}{\sigma(m+\sigma)^2}
       =\ln(1+m/y)-\frac{m}{m+y}.
\]
Dividing the bound on $\sigma V_v(\sigma)$ by $\sigma(m+\sigma)^2$
and applying Tonelli's theorem separately to the two nonnegative
integrands gives
\[
 J_v\le\frac1{m^2}\int_0^1 S_m'(x)h_m(\alpha(x))\dd x
    -\int_0^1 x^{n-1} h_m(t_0\xi(x))\dd x .
\]
Both integrals converge since the only singularity is logarithmic
at $x=1$. To evaluate the first, write
\[
 h_m(\alpha(x))=-2\ln(1-x)+
 \mathcal R\left((1-x)^2,x/\psi_m(x)\right).
\]
Integrating by parts with $x^j-1$ gives
$-j\int_0^1 x^{j-1}\ln(1-x)\dd x=H_j$.
Thus the term $-2\ln(1-x)$ contributes
$(2/m)\sum_{i=1}^m H_{2i-1}$ to the bound on $mJ_v$.
Reversing the order of summation gives
\[
 \sum_{i=1}^m H_{2i-1}
 =mH_{2m}-\sum_{j=1}^{2m}\frac{\lfloor j/2\rfloor}{j}
 =m(H_{2m}-1)+\frac{O_m}{2}.
\]
For the subtracted integral we need a lower bound.
Using $h_m(y)\ge\ln(m/y)-1$ and
$n\int_0^1 x^{n-1}\ln x\dd x=-1/n$ gives
\[
 n\int_0^1 x^{n-1}h_m(t_0\xi(x))\dd x
 \ge\ln\frac m{t_0}-1-\frac1n+2H_n\ge\ln\frac{mn^2}{t_0},
\]
where the trapezoidal rule for $1/x$ gives
$H_n\ge\ln n+1/2+1/(2n)$. Multiplying the bound on $J_v$ by
$m$ and combining the estimates proves \eqref{combined-est}.
\end{proof}

We next bound the integral by integrating a polynomial against
$\nu_m$. The same estimate will apply at every vertex, regardless
of whether its degree is $d$.

\begin{lemma}\label{average}
For every integer $m\ge5$,
\[
 \int_0^1\mathcal R\left((1-x)^2,\frac{x}{\psi_m(x)}\right)\dd\nu_m(x)
 < T_m:=2\ln m+1+\ln\frac m{m-2}-2H_{2m}-\frac{O_m}m .
\]
\end{lemma}
\begin{proof}
Write $y=(1-x)^2$ and $X=y+x/\psi_m(x)$. Then
$\mathcal R(y,x/\psi_m(x))=\ln X-1+y/X$.
The tangent bound $\ln X\le \rho X-1-\ln\rho$ reduces the
problem to bounding $\rho X+y/X$. We use the following values of
$\rho$ and coefficients of $W(x)=\sum_{j=0}^4 c_jx^j$.
\[
\begin{array}{c|c|ccccc}
m&\rho&c_0&c_1&c_2&c_3&c_4\\ \hline
5\text{--}8   &2     &3&2.2 &1  &0&0\\
9,10          &2     &3&2.25&1.5&0&0\\
11,12         &1.98  &3&2.3 &1.8&0&0\\
13\text{--}17 &1.97  &3&2.5 &2  &1&0\\
18\text{--}26 &1.915 &3&2.4 &1.6&1&2\\
\ge27         &1.88  &3&3   &1  &2&4
\end{array}
\]
We claim that
\[
 \rho X+y/X\le x+yW(x)\qquad(0\le x\le1).
\]
To check this inequality, take each polynomial $p$ in the minimum
defining $\psi_m$ and clear denominators. It suffices to show that
\[
 \Pi_p(x)=\bigl[(x+yW(x))p-\rho(x+yp)\bigr](x+yp)-yp^2
\]
is nonnegative on $[0,1]$. Indeed, when $p(x)=\psi_m(x)$ the factor
cleared is $p(x)^2X>0$. Each $p$ has degree at most $14$, so
$\deg\Pi_p\le36$. Writing $\Pi_p(x)=\sum_{j=0}^{36}a_jx^j$,
we obtain the identity
\[
 (1+t)^{36}\Pi_p\left(\frac{t}{1+t}\right)
 =\sum_{i=0}^{36}\left(\sum_{j=0}^{i}
                  \binom{36-j}{i-j}a_j\right)t^i .
\]
For $5\le m\le27$ there are four choices of $p$ for each $m$,
and for $m=28$ there are three. Of the $95\cdot37=3515$
coefficients, exactly $24$ vanish, namely those with $i=0$
and $5\le m\le10$. After division by $\binom{36}{i}$, the
remaining coefficients have minimum $17/15600>1/1000$,
attained at $m=13$, $p=P(8,10)/13$ and $i=35$.
These comparisons use only rational arithmetic. For $m>28$
the polynomials are unchanged.
Taking $t=x/(1-x)$ and using continuity at $1$ proves the claim.

It follows that the integrand is at most
$-1-\ln\rho-(1-x)+(1-x)^2W(x)$. Since
$\int_0^1x^{h-2}(1-x)^2\dd x=2/((h-1)h(h+1))$ for $h>1$,
its integral is at most
\[
 I_m=-1-\ln\rho+\frac1m\sum_{i=1}^m
 \left(\sum_{j=0}^4\frac{2(2i-1)c_j}
 {(2i+j-1)(2i+j)(2i+j+1)}-\frac1{2i}\right).
\]
After extracting powers of two, we apply both bounds in
\eqref{logseries} to $\ln m$, $\ln(m/(m-2))$ and $\ln\rho$ to obtain
\[
 0.00227<T_6-I_6<0.00230,\qquad
 T_m-I_m>0.00230\quad(5\le m\le28,\ m\ne6).
\]
Thus $T_m-I_m>1/500$ for $5\le m\le28$.

For $m>28$ the coefficients are fixed and $W(1)=13$.
Each summand in parentheses with $i>28$ is at most
$(26/(2i+1)-1)/(2i)<0$, whereas the sum of the first $28$
is positive. Hence $I_m\le I_{28}$. Conversely, $T_m$ is
increasing for $m\ge28$. Indeed, the midpoint estimate
$\ln((m+1)/m)\ge2/(2m+1)$ gives
\begin{align*}
 T_{m+1}-T_m
 &=2\ln\frac{m+1}m-\frac4{2m+1}
   +\frac{O_m}{m(m+1)}-\ln\left(1+\frac2{(m-2)(m+1)}\right)\\
 &\ge\frac1{m(m+1)}\left(O_m-\frac{2m}{m-2}\right)>0,
\end{align*}
since $O_m\ge O_{28}>56/26$. Thus $I_m<T_m$ for all $m\ge5$.
\end{proof}

\begin{proof}[\textbf{Proof of Proposition~\ref{strong}}]
To compare the local bound with $g$, write
$f(x)=\ln x+\ln(x-2)/(x-3)$ for $x\ge5$.
Thus $g=f(d+1)/(d+1)$ by \eqref{logbase}.
For $m=m_v$, Lemmas~\ref{combined} and~\ref{average} give
\begin{align*}
 J_v
 &<\frac{2\ln m-1+\ln(m/(m-2))}{m}
      -\frac1n\ln\frac{mn^2}{t_0}\\
 &=\ln m-\frac1m-(m-3)\frac{f(m)}m-\frac1n\ln\frac{mn^2}{t_0}.
\end{align*}
Since $\ln(1+x)/x$ decreases for $x>0$,
$f(d+1)-f(m)\le\ln((d+1)/m)\le(d+1-m)/m$. Hence
\[
 (m-3)\left(\frac{f(m)}m-g\right)
 \ge\frac{d+1-m}{d+1}\,\frac{m-3}m\bigl(f(m)-1\bigr)
 \ge\varepsilon(d+1-m).
\]
For the last step, $\ln x\ge2(x-1)/(x+1)$ for $x\ge1$ gives
$f(m)\ge\ln m+2/(m-1)\ge\ln5+1/2$, since the middle expression
increases for $m\ge5$. Thus $(m-3)(f(m)-1)/m>0.42\ge(d+1)\varepsilon$.
We have proved
\begin{equation}\label{goal}
 J_v<\ln m-\frac1m-g(m-3)-\varepsilon(d+1-m)
            -\frac1n\ln\frac{mn^2}{t_0}.
\end{equation}
Finally, substitute \eqref{goal} into \eqref{identity}. At each
vertex the two terms involving $(\ln m)/n$ cancel, leaving
$(1+\ln(n^2/t_0))/n$. Since $m-3=d_H(v)-2$ and $d+1-m=d-d_H(v)$,
\begin{align*}
 \ln\tau(H)
 &>-\ln n+1+\ln\frac{n^2}{t_0}
   +g\sum_v(d_H(v)-2)+\varepsilon\sum_v(d-d_H(v))\\
 &=2g\mu+\varepsilon A+1+\ln\frac{n}{t_0}-2g,
\end{align*}
by the degree-sum formula and the definition of $A$.
Since $n>2d+2$, $t_0=11(d+1)/5$ and $g$ decreases with $d$,
\[
 1+\ln\frac n{t_0}>1+\ln\frac{10}{11}>
 \frac13\left(\ln6+\frac{\ln4}{3}\right)\ge2g.
\]
Thus $\ln\tau(H)>2g\mu+\varepsilon A$. As $n_2(H)=0$, this gives
$F(H)>2\varepsilon$ by \eqref{excess}, contradicting \eqref{eq:counterexample}.
\end{proof}

\section*{Declarations}

\noindent\textbf{Generative AI and AI-assisted technologies.}
During the preparation of this work, the authors used ChatGPT
(OpenAI) and Claude (Anthropic) to assist in exploring potential
approaches to the proof of the main theorem and revising the
manuscript. All AI-generated suggestions were verified and
refined by the authors, who take full responsibility for the
correctness and originality of the paper.
\smallskip

\noindent\textbf{Funding.}
The work was supported by the National Natural Science Foundation of China (Grant No.\ 12271251), the Fundamental Research Funds for the Central Universities (Grant No.\ \mbox{NJ2026048}) and the China Scholarship Council (CSC No.\ 202606830081).
\smallskip

\noindent\textbf{Conflict of interest.}
The authors declare that they have no conflict of interest.
\smallskip

\noindent\textbf{Data availability.}
No datasets were generated or analyzed during this study.

\end{document}